\documentclass[runningheads]{llncs}
\usepackage[T1]{fontenc}
\usepackage{newtxtext}
\usepackage[varvw]{newtxmath}
\usepackage{graphicx,amsmath,booktabs}
\usepackage{algorithm}
\usepackage[noend]{algpseudocode}
\usepackage{url}
\usepackage{microtype}
\usepackage[hidelinks]{hyperref}
\graphicspath{{./}}
\newcommand{\R}{\mathbb{R}}
\newcommand{\E}{\mathbb{E}}
\newcommand{\Lie}{\mathrm{L}}
\newcommand{\Str}{\mathrm{S}}
\newcommand{\id}{\mathrm{id}}
\newcommand{\inner}[2]{\langle #1,#2\rangle}

\renewcommand{\qed}{\hfill$\square$}
\begin{document}
\title{Operator Splitting Architectures for\\ Neural Stochastic and Ordinary Differential Equations: Theory and Application}
\titlerunning{Operator Splitting Architectures for Neural ODEs}
\author{J\"urgen Geiser}
\authorrunning{J. Geiser}
\institute{Geiser Data Science, Berlin, Germany\\\email{juergen.geiser@geiserdatascience.com}}
\maketitle

\begin{abstract}
Neural ordinary differential equations (Neural ODEs) define a model through a learned vector field and a numerical solver, so the network is in fact a time-stepping scheme. We study \emph{operator splitting architectures}: the vector field is decomposed into a known or structurally constrained part with an analytically computable flow and a learned nonlinear residual, and one network layer is a Lie--Trotter, Strang or higher-order composition of the subflows. We prove local and global error bounds in terms of Lie brackets of the subfields, the even order of symmetric compositions and fourth order for the triple-jump composition. We show unconditional, stiffness-independent contractivity and gradient bounds for split layers whose linear part has negative logarithmic norm, and invertibility of the layers. We also give a universal approximation result for split Neural ODEs and a modified-equation analysis of the vector field that a fixed-step network actually learns. The framework is extended to Neural SDEs. For split SDEs we derive closed-form stationary variances for Ornstein--Uhlenbeck dynamics, which have weak order one for Euler--Maruyama and Lie and order two for Strang, as well as exact mean-square stability and positivity results for geometric noise. A further proposition shows that mid-step noise placement halves the leading pathwise error. Seven reproducible Python experiments, with up to five seeds each, confirm the predicted orders (observed $1.00$, $2.00$, $4$) and the stiffness-robustness. They also show that split models trained at one step size transfer to other step sizes with essentially unchanged error, whereas unsplit models with the same prior knowledge degrade by factors of $2$ to $50$. In a learned Neural SDE, the Strang placement halves the pathwise error of Euler--Maruyama and Lie models with the same prior. The results separate the benefit of numerical structure from that of prior knowledge and quantify the additional computational cost.
\end{abstract}

%=====================================================================
\section{Introduction}\label{sec:intro}
%=====================================================================
Residual networks can be read as explicit Euler discretisations of an ordinary differential equation \cite{e2017,haber2018,lu2018}. Neural ODEs \cite{chen2018} make this view explicit: the hidden state $z(t)\in\R^d$ obeys $\dot z=f_\theta(z,t)$, and a forward pass calls an ODE solver. The continuous-time view brought adjoint-based training \cite{chen2018,gholami2019}, models for irregularly sampled time series \cite{rubanova2019,kidger2020}, stochastic extensions \cite{tzen2019,li2020,kidger2021,oh2024} and a large literature on stability and regularisation \cite{haber2018,finlay2020,kelly2020,massaroli2020}. It also exposed a basic tension. A trained model is never the exact flow of $f_\theta$: it is the composition of solver steps. Ott et al.~\cite{ott2021} showed that a Neural ODE trained with a coarse fixed-step solver may only be meaningful together with that solver, so the learned ``vector field'' is not a discretisation-independent object.

Operator splitting \cite{trotter1959,strang1968,mclachlan2002,hairer2006,blanes2016} is the classical way to build time-stepping schemes from simpler pieces. The vector field is written as $f=a+b$, and the flows of $a$ and $b$ are composed. The method is powerful when the subflows are cheap or exact, for example linear flows, conservative flows and stochastic flows with closed-form solutions. Splitting is already used to design networks. It yields symplectic networks for Hamiltonian systems \cite{jin2020,zhong2020,greydanus2019}, splitting-based PDE solvers such as DOSnet \cite{lan2023}, and the training of neural differential-algebraic equations \cite{koch2024}. Universal differential equations \cite{rackauckas2020} combine known mechanistic terms with learned residuals in a single right-hand side, but treat the combined field with a generic solver.

This paper develops \emph{operator splitting architectures for Neural ODEs} as a unified framework and analyses it in depth. One layer of a Split Neural ODE is a composition of subflows. Typically these are an exact matrix exponential for a known or structurally constrained linear part and a cheap integrator for a learned nonlinear residual, with weights shared over time. It is a substantially extended and fully rewritten version of our preliminary works on split Neural ODEs \cite{geiser2026} and split Neural SDEs \cite{geiser2026sde}. Here the theory is completed with full proofs and new results, and every experiment is redesigned with repeated seeds and matched-prior baselines.

\paragraph{Contributions.}
\begin{enumerate}
\item \emph{Architecture.} We define Lie, Strang and composition (triple-jump) split layers with exact linear and approximate residual subflows (Sect.~\ref{sec:arch}). We also give a complete parametrisation of linear parts with a prescribed logarithmic-norm bound (Lemma~\ref{lem:param}).
\item \emph{Accuracy theory.} We prove local error formulas with explicit Lie-bracket leading terms, even order of symmetric layers, a global bound via one-sided Lipschitz constants, and fourth order of the triple jump (Theorems~\ref{thm:local}--\ref{thm:yoshida}).
\item \emph{Stability and trainability.} We prove stiffness-independent contractivity and bounds on state and parameter gradients for split layers (Theorem~\ref{thm:stab}, Corollary~\ref{cor:stiff}, Theorem~\ref{thm:grad}), and invertibility with a convergent reconstruction iteration (Theorem~\ref{thm:rev}).
\item \emph{Learning theory.} We prove a universal approximation theorem for split Neural ODEs and a modified-equation result. The latter explains why monolithic fixed-step models do not transfer across step sizes and split models do (Theorems~\ref{thm:uat} and \ref{thm:modified}).
\item \emph{Stochastic extension.} We give exact closed-form weak analysis for Ornstein--Uhlenbeck dynamics and exact mean-square stability and positivity for geometric noise. We also prove a noise-placement result that predicts a factor two in pathwise accuracy (Sect.~\ref{sec:sde}).
\item \emph{Experiments.} Seven reproducible NumPy experiments confirm each theoretical prediction. The neural comparisons use matched-prior baselines, so the effect of splitting is separated from the effect of prior knowledge (Sect.~\ref{sec:exp}).
\end{enumerate}

\paragraph{Outline.} Section~\ref{sec:related} reviews related work. Section~\ref{sec:prelim} collects preliminaries and Sect.~\ref{sec:arch} defines the architectures. Accuracy is analysed in Sect.~\ref{sec:accuracy}, and stability, gradients and reversibility in Sect.~\ref{sec:stability}. Section~\ref{sec:learning} treats approximation and learning, and Sect.~\ref{sec:sde} the stochastic extension. Section~\ref{sec:exp} reports the experiments, and Sect.~\ref{sec:discussion} discusses limitations and concludes.

%=====================================================================
\section{Related Work}\label{sec:related}
%=====================================================================
\paragraph{Neural ODEs and continuous-depth models.}
The dynamical-systems view of deep learning was proposed by E~\cite{e2017} and developed into stable architectures by Haber and Ruthotto \cite{haber2018}. Lu et al.~\cite{lu2018} interpreted several architectures as specific numerical schemes. Neural ODEs \cite{chen2018} introduced adaptive solvers and adjoint gradients. Augmented Neural ODEs \cite{dupont2019} addressed topological limitations, and Massaroli et al.~\cite{massaroli2020} systematised design choices; software is surveyed in \cite{poli2020}. Regularisation for cheaper solves was studied in \cite{finlay2020,kelly2020}. Gradient accuracy and memory have been improved by checkpointing \cite{gholami2019}, reversible integrators \cite{zhuang2021} and reversible residual networks \cite{gomez2017}. Our reversibility result (Theorem~\ref{thm:rev}) gives a splitting-based analogue. Ott et al.~\cite{ott2021} showed that fixed-step training can produce models that are only valid with the training solver. Theorem~\ref{thm:modified} gives an explicit modified-equation explanation and shows how splitting with exact subflows mitigates the effect.

\paragraph{Structure-preserving and hybrid models.}
Hamiltonian neural networks \cite{greydanus2019}, SympNets \cite{jin2020} and Symplectic ODE-Net \cite{zhong2020} build geometric structure into the model, often by splitting kinetic and potential parts. Universal differential equations \cite{rackauckas2020} add neural residuals to mechanistic models. DOSnet \cite{lan2023} unrolls an operator-splitting scheme for evolutionary PDEs with learnable components. Koch et al.~\cite{koch2024} use splitting to learn neural differential-algebraic equations. Exponential integrators \cite{hochbruck2010} treat stiff linear parts exactly and are closely related to our linear--residual layers. We differ from these works in the analysis: we give error, stability, gradient, approximation and transfer results for the learned layer itself, and a matched-prior experimental protocol.

\paragraph{Splitting methods.}
Lie--Trotter \cite{trotter1959} and Strang \cite{strang1968} splittings, their Lie-algebraic analysis and composition methods \cite{yoshida1990} are covered in the monographs \cite{hairer2006,blanes2016} and the survey \cite{mclachlan2002}. Splitting for advection--diffusion--reaction problems is treated in \cite{hundsdorfer2003}. Logarithmic norms \cite{soderlind2006} provide the natural tool for the contractivity analysis.

\paragraph{Neural SDEs and stochastic splitting.}
Neural SDEs appear as latent-variable models \cite{tzen2019}, with scalable adjoints \cite{li2020} and as GANs \cite{kidger2021}. Oh et al.~\cite{oh2024} showed that the choice of diffusion term matters for stability on irregular time series. They proposed Langevin-type, linear-noise and geometric Neural SDEs, whose diffusion subflows are available in closed form; this motivates the stochastic part of our framework. Weak and strong convergence of SDE integrators is classical \cite{kloeden1992,milstein2004,talay1990}. Splitting schemes for SDEs include the Ninomiya--Victoir method \cite{ninomiya2008} and splittings for Langevin dynamics \cite{leimkuhler2013}. Mean-square stability of integrators is analysed in \cite{higham2000}.

%=====================================================================
\section{Preliminaries}\label{sec:prelim}
%=====================================================================
We write $\|\cdot\|$ for the Euclidean norm on $\R^d$ and for the induced matrix norm, and $\inner{\cdot}{\cdot}$ for the inner product. For a $C^1$ vector field $a:\R^d\to\R^d$, $\varphi^a_t$ denotes its flow and $a'(z)$ its Jacobian. The Lie bracket of two $C^1$ vector fields is
\begin{equation}\label{eq:bracket}
[a,b](z) := b'(z)\,a(z)-a'(z)\,b(z),
\end{equation}
so that $[a,b]=0$ if and only if the flows commute (see \cite[Sect.~III.5]{hairer2006}).

\begin{definition}[Logarithmic norm and one-sided Lipschitz constant]
The logarithmic norm of $A\in\R^{d\times d}$ is $\mu(A)=\lim_{\epsilon\downarrow0}(\|I+\epsilon A\|-1)/\epsilon$. For the Euclidean norm, $\mu(A)=\lambda_{\max}\big(\tfrac12(A+A^\top)\big)$ \cite{soderlind2006}. A vector field $g$ has one-sided Lipschitz constant $\nu$ if $\inner{g(x)-g(y)}{x-y}\le\nu\|x-y\|^2$ for all $x,y$.
\end{definition}

\begin{lemma}[Flow bounds]\label{lem:flow}
(i) $\|e^{tA}\|\le e^{t\mu(A)}$ for $t\ge0$.
(ii) If $g$ has one-sided Lipschitz constant $\nu$, then $\|\varphi^g_t(x)-\varphi^g_t(y)\|\le e^{\nu t}\|x-y\|$ for $t\ge0$.
(iii) If $g\in C^{q}$ with bounded derivatives on a set containing the trajectory, then $h\mapsto\varphi^g_h(z)$ is $C^{q+1}$ and
$\varphi^g_h(z)=z+hg(z)+\tfrac{h^2}{2}g'g(z)+O(h^3)$ for $q\ge2$.
\end{lemma}
\begin{proof}
For (ii) set $e(t)=\varphi^g_t(x)-\varphi^g_t(y)$. Then $\tfrac{d}{dt}\tfrac12\|e\|^2=\inner{g(\varphi^g_t(x))-g(\varphi^g_t(y))}{e}\le\nu\|e\|^2$, and Gronwall's lemma gives $\|e(t)\|^2\le e^{2\nu t}\|e(0)\|^2$. Item (i) is (ii) for $g(z)=Az$, since $\inner{A(x-y)}{x-y}\le\mu(A)\|x-y\|^2$. For (iii), differentiate $\dot z=g(z)$: $\ddot z=g'(z)g(z)$. Smoothness in $h$ follows from the smooth dependence of solutions on time and data, and Taylor's theorem gives the expansion.\qed
\end{proof}

%=====================================================================
\section{Operator Splitting Architectures}\label{sec:arch}
%=====================================================================
\subsection{Model class}
Let $x$ be an input, $h_\eta$ an encoder with $z_0=h_\eta(x)$, and $F_\psi$ a readout. We consider vector fields
\begin{equation}\label{eq:split-field}
f_\theta(z)=a(z)+r_\theta(z),\qquad a(z)=Az,
\end{equation}
where $A$ is either \emph{known} (physical prior, e.g.\ a linearisation, a damping or a rotation) or \emph{learned within a constrained class} (Lemma~\ref{lem:param}), and $r_\theta$ is a neural residual. All results extend to $a$ nonlinear with a computable flow, and to more than two subfields $f=\sum_i f_i$; we use \eqref{eq:split-field} for clarity. Time dependence is handled by appending $t$ to the state.

\begin{definition}[Split layers]\label{def:layers}
Let $\Phi^r_h$ be a one-step approximation of the residual flow $\varphi^{r}_h$, for example Heun's method
\begin{equation}\label{eq:heun}
\Phi^{r}_h(z)=z+\tfrac h2\big(r(z)+r(z+hr(z))\big).
\end{equation}
The \emph{Lie layer}, \emph{Strang layer} and \emph{triple-jump layer} are
\begin{align}
\Psi^{\Lie}_h&=\Phi^{r}_h\circ e^{hA}, \label{eq:lie}\\
\Psi^{\Str}_h&=e^{\frac h2A}\circ\Phi^{r}_h\circ e^{\frac h2A}, \label{eq:strang}\\
\Psi^{\mathrm{TJ}}_h&=\Psi^{\Str}_{\gamma_1h}\circ\Psi^{\Str}_{\gamma_2h}\circ\Psi^{\Str}_{\gamma_1h},\quad
\gamma_1=\frac{1}{2-2^{1/3}},\ \gamma_2=-\frac{2^{1/3}}{2-2^{1/3}}. \label{eq:tj}
\end{align}
A Split Neural ODE with $N$ steps on $[0,T]$, $h=T/N$, is $x\mapsto F_\psi\big((\Psi_h)^N(h_\eta(x))\big)$, with weights shared across steps. With exact residual flows, $\Phi^r=\varphi^r$, we speak of \emph{exact-subflow} layers.
\end{definition}

The \emph{monolithic} baselines are $z\mapsto z+hf(z)$ (Euler) and Heun's method applied to the full field $f$. When $f=Az+r_\theta$ with the same known $A$ we call these \emph{prior} (matched-prior) baselines. When $f=r_\theta$ is a network that must learn all dynamics we call them \emph{mono} baselines. The matched-prior baselines are the decisive comparison: they have exactly the same information and the same parameters as the split models and differ only in the numerical composition.

\begin{lemma}[Parametrisation of contractive linear parts]\label{lem:param}
Let $\varepsilon>0$, $L$ lower triangular and $S\in\R^{d\times d}$. Then $A=-(LL^\top+\varepsilon I)+(S-S^\top)$ satisfies $\mu(A)\le-\varepsilon$. Conversely, every $A$ with $\mu(A)\le-\varepsilon$ has this form.
\end{lemma}
\begin{proof}
The symmetric part of $A$ is $-(LL^\top+\varepsilon I)\preceq-\varepsilon I$, because $S-S^\top$ is skew. Hence $\mu(A)=\lambda_{\max}(\mathrm{sym}A)\le-\varepsilon$. Conversely, if $\lambda_{\max}(\mathrm{sym}A)\le-\varepsilon$, then $M=-(\mathrm{sym}A+\varepsilon I)$ is symmetric positive semi-definite and has a Cholesky factorisation $M=LL^\top$ with $L$ lower triangular. Moreover $\mathrm{skew}A=\tfrac12(A-A^\top)=S-S^\top$ with $S$ the strictly lower triangular part of $\mathrm{skew}A$.\qed
\end{proof}

\subsection{Algorithm and cost}
Algorithm~\ref{alg:strang} gives one training step for a Strang Split Neural ODE. The matrix exponentials $e^{\frac h2A}$ are computed once per forward pass by scaling and squaring \cite{hairer2006}, or are fixed if $A$ is known. With a learned $A$ the exponential is differentiated through the same polynomial. Per step, the Strang layer costs two network evaluations (Heun) plus two $d\times d$ matrix--vector products. This is the same number of network evaluations as monolithic Heun and twice that of Euler. All gradients are exact gradients of the discrete loss (discretise-then-optimise). The reverse sweep applies $e^{\frac h2A^\top}$ and the transposed Heun Jacobian.

\begin{algorithm}[t]
\caption{One training step of a Strang Split Neural ODE}\label{alg:strang}
\begin{algorithmic}[1]
\Require batch $\{(z_0^{(i)},(y_n^{(i)})_{n=1}^N)\}$, step $h$, parameters $\theta$ (residual), optionally $(L,S)$ (linear part)
\State $A\gets$ known matrix, or $A\gets-(LL^\top+\varepsilon I)+(S-S^\top)$ \Comment{Lemma~\ref{lem:param}}
\State $E\gets\exp(\tfrac h2A)$ \Comment{scaling and squaring}
\For{$n=0,\dots,N-1$}
\State $u\gets Ez_n$; \quad $k_1\gets r_\theta(u)$; \quad $k_2\gets r_\theta(u+hk_1)$
\State $z_{n+1}\gets E\big(u+\tfrac h2(k_1+k_2)\big)$
\EndFor
\State $\mathcal L\gets\frac{1}{BNd}\sum_{i,n}\|z_n^{(i)}-y_n^{(i)}\|^2$ (masked for missing observations)
\State backpropagate through the unrolled composition; Adam update with gradient clipping
\end{algorithmic}
\end{algorithm}

%=====================================================================
\section{Accuracy Analysis}\label{sec:accuracy}
%=====================================================================
Throughout this section, $a,b$ are $C^3$ vector fields whose derivatives up to order three are bounded on a compact neighbourhood $K$ of the trajectories considered. Then all expansions below hold uniformly on $K$, and constants depend on these bounds. We write $\varphi_h=\varphi^{a+b}_h$.

\begin{theorem}[Local errors]\label{thm:local}
For exact subflows and $z\in K$,
\begin{align}
\varphi^b_h\circ\varphi^a_h(z)-\varphi_h(z)&=\tfrac{h^2}{2}[a,b](z)+O(h^3),\label{eq:lie-local}\\
\varphi^a_{h/2}\circ\varphi^b_h\circ\varphi^a_{h/2}(z)-\varphi_h(z)&=O(h^3).\label{eq:strang-local}
\end{align}
More precisely, $\|\varphi^b_h\circ\varphi^a_h(z)-\varphi_h(z)\|\le\tfrac{h^2}{2}\|[a,b](z)\|+C_\Lie h^3$ and $\|\Psi^{\Str}_h(z)-\varphi_h(z)\|\le C_\Str h^3$. Here $C_\Lie$ and $C_\Str$ depend on bounds of $a,b$ and their derivatives up to order three on $K$.
\end{theorem}
\begin{proof}
Set $y=\varphi^a_h(z)=z+ha+\tfrac{h^2}{2}a'a+O(h^3)$, where $a,a'$ are evaluated at $z$ (Lemma~\ref{lem:flow}(iii)). Expanding $b(y)=b+hb'a+O(h^2)$ and $b'(y)b(y)=b'b+O(h)$ gives
\[
\varphi^b_h(y)=y+hb(y)+\tfrac{h^2}{2}b'b(y)+O(h^3)
=z+h(a+b)+h^2\big(\tfrac12a'a+b'a+\tfrac12b'b\big)+O(h^3).
\]
The exact flow satisfies $\varphi_h(z)=z+h(a+b)+\tfrac{h^2}{2}(a+b)'(a+b)+O(h^3)$, with second-order term $\tfrac{h^2}{2}(a'a+a'b+b'a+b'b)$. Subtracting gives $\tfrac{h^2}{2}(b'a-a'b)=\tfrac{h^2}{2}[a,b]$.

For Strang, the same calculation first gives $w=\varphi^b_h\circ\varphi^a_{h/2}(z)=z+h(\tfrac12a+b)+h^2\big(\tfrac18a'a+\tfrac12b'a+\tfrac12b'b\big)+O(h^3)$. Then $\varphi^a_{h/2}(w)=w+\tfrac h2a(w)+\tfrac{h^2}{8}a'a(w)+O(h^3)$ with $a(w)=a+a'(\tfrac h2a+hb)+O(h^2)$. Collecting terms,
\[
\varphi^a_{h/2}(w)=z+h(a+b)+h^2\big(\tfrac18+\tfrac14+\tfrac18\big)a'a+\tfrac{h^2}{2}\big(b'a+a'b+b'b\big)+O(h^3),
\]
which agrees with $\varphi_h(z)$ up to $O(h^3)$. For the explicit bounds, let $e(h)$ be either difference. Then $e\in C^3$ in $h$ by Lemma~\ref{lem:flow}(iii), and $e(0)=e'(0)=0$. Moreover $e''(0)=[a,b](z)$ for Lie and $e''(0)=0$ for Strang. Taylor's theorem with remainder $\tfrac{h^3}{6}\sup|e'''|$ yields the claims.\qed
\end{proof}

\begin{remark}
If $[a,b]\equiv0$, the flows commute and $\varphi^{a+b}_h=\varphi^b_h\circ\varphi^a_h$ exactly \cite[Lemma III.5.4]{hairer2006}. Both splittings are then exact for all $h$; this happens, e.g., for geometric Brownian motion in Sect.~\ref{sec:sde}. The leading Strang error is a combination of the double brackets $[a,[a,b]]$ and $[b,[b,a]]$ \cite{hairer2006,blanes2016}; it is also controlled by commutators.
\end{remark}

The next result explains why the Strang layer is of even order, and it underlies the triple jump.

\begin{lemma}[Symmetric methods have even order]\label{lem:even}
Let $\Psi_h$ be a smooth one-step map with $\Psi_0=\id$ that is \emph{symmetric}, $\Psi_{-h}=\Psi_h^{-1}$, and has local error $\Psi_h(z)-\varphi_h(z)=h^{p+1}C(z)+O(h^{p+2})$ with $C\not\equiv0$. Then $p$ is even.
\end{lemma}
\begin{proof}
Write $\Psi_h=\varphi_h+h^{p+1}C+O(h^{p+2})$. The inverse map then satisfies $\Psi_h^{-1}=\varphi_{-h}-h^{p+1}C+O(h^{p+2})$. To see this, apply $\varphi_{-h}$ to $\Psi_h(z)$: since $\varphi_{-h}=\id+O(h)$ with smooth dependence, $\varphi_{-h}(\Psi_h(z))=z+h^{p+1}C(z)+O(h^{p+2})$, and solving for $z$ gives the claim. On the other hand, replacing $h$ by $-h$ gives $\Psi_{-h}=\varphi_{-h}+(-h)^{p+1}C+O(h^{p+2})$. Symmetry forces $(-1)^{p+1}=-1$, i.e.\ $p$ is even.\qed
\end{proof}

The Strang layer with exact subflows is symmetric, because $(\varphi^a_{h/2}\varphi^b_h\varphi^a_{h/2})^{-1}=\varphi^a_{-h/2}\varphi^b_{-h}\varphi^a_{-h/2}$. With the Heun residual, which is not symmetric, the layer has order two by Theorem~\ref{thm:local} combined with the $O(h^3)$ local error of Heun's method; Lemma~\ref{lem:even} then no longer applies.

\begin{theorem}[Triple jump, order four]\label{thm:yoshida}
Let $S_h$ be a symmetric one-step map of order two, i.e.\ $S_h=\varphi_h+h^3C+O(h^4)$. Then $\Psi^{\mathrm{TJ}}_h=S_{\gamma_1h}S_{\gamma_2h}S_{\gamma_1h}$ with $\gamma$ from \eqref{eq:tj} has local error $O(h^5)$.
\end{theorem}
\begin{proof}
Because $2\gamma_1+\gamma_2=1$, the composition is consistent. A composition of maps of the form $\varphi_{c h}+O(h^3)$ has error equal to the sum of the individual errors up to $O(h^4)$, since $\varphi_{s}(x+\delta)=\varphi_s(x)+\delta+O(s\delta)$. Hence $\Psi^{\mathrm{TJ}}_h=\varphi_h+(2\gamma_1^3+\gamma_2^3)h^3C+O(h^4)$, and $2\gamma_1^3+\gamma_2^3=0$ by the choice of $\gamma$. The local error is therefore $O(h^4)$, i.e.\ the order is at least three. The composition is symmetric because it is a palindrome of symmetric maps, so by Lemma~\ref{lem:even} its order is even, i.e.\ at least four.\qed
\end{proof}

\begin{theorem}[Global error]\label{thm:global}
Let $f=a+b$ have one-sided Lipschitz constant $\nu$ on $K$. Let the layer $\Psi_h$ have local error $\|\Psi_h(z)-\varphi_h(z)\|\le Ch^{p+1}$ for $z\in K$, and let the numerical states $z_n=\Psi_h^n(z_0)$ remain in $K$. Then, with $t_n=nh$,
\begin{equation}\label{eq:global}
\|z_N-\varphi_T(z_0)\|\le Ch^{p+1}\sum_{k=0}^{N-1}e^{\nu(T-t_{k+1})}\le C h^{p}\,\frac{e^{\nu T}-1}{\nu}\quad(\nu\ne0),
\end{equation}
and $\le CTh^p$ for $\nu=0$. In particular, for $\nu<0$ the bound is uniform in $T$: $\|z_N-\varphi_T(z_0)\|\le Ch^p/|\nu|$.
\end{theorem}
\begin{proof}
Telescoping with $\varphi_{T-t_k}=\varphi_{T-t_{k+1}}\circ\varphi_h$ gives
\[z_N-\varphi_T(z_0)=\sum_{k=0}^{N-1}\big[\varphi_{T-t_{k+1}}(\Psi_h(z_k))-\varphi_{T-t_{k+1}}(\varphi_h(z_k))\big]\]
(``Lady Windermere's fan''). By Lemma~\ref{lem:flow}(ii), each summand is at most $e^{\nu(T-t_{k+1})}Ch^{p+1}$. The geometric sum is bounded by $\int_0^Te^{\nu s}ds/h=(e^{\nu T}-1)/(\nu h)$ for $\nu>0$; for $\nu<0$ use $\sum_{k\ge0}e^{\nu kh}h\le h+\int_0^\infty e^{\nu s}ds$.\qed
\end{proof}

By Theorems~\ref{thm:local}--\ref{thm:global}, exact-subflow Lie layers converge with order one, Strang layers with order two and triple-jump layers with order four. With Heun residual subflows, Lie and Strang keep orders one and two. The error constants depend on commutators rather than on the size of $A$ alone. This is the key difference from monolithic integrators, whose error constants grow with $\|A\|$. Experiment~1 (Sect.~\ref{sec:exp1}) confirms the orders and the commutator dependence.

%=====================================================================
\section{Stability, Gradients and Reversibility}\label{sec:stability}
%=====================================================================
We now consider the layer with a Heun residual \eqref{eq:heun}. Assume $r$ is globally Lipschitz with constant $\ell$ and has one-sided Lipschitz constant $\nu_r\le\ell$, and that $\mu(A)\le-\alpha$.

\begin{theorem}[Stiffness-independent contractivity]\label{thm:stab}
For all $h>0$ and $x,y\in\R^d$:
\begin{enumerate}
\item[(i)] exact-subflow Lie and Strang layers satisfy $\|\Psi_h(x)-\Psi_h(y)\|\le e^{(\nu_r-\alpha)h}\|x-y\|$;
\item[(ii)] Lie and Strang layers with Heun residual satisfy $\|\Psi_h(x)-\Psi_h(y)\|\le\big(1+h\ell+\tfrac{(h\ell)^2}{2}\big)e^{-\alpha h}\|x-y\|\le e^{(\ell-\alpha)h}\|x-y\|$.
\end{enumerate}
Consequently, if $\nu_r<\alpha$ (resp.\ $\ell<\alpha$), the Split Neural ODE $(\Psi_h)^N$ is a contraction for every step size, with constant $e^{-(\alpha-\nu_r)T}$ (resp.\ $e^{-(\alpha-\ell)T}$). None of these constants depends on $\|A\|$.
\end{theorem}
\begin{proof}
By Lemma~\ref{lem:flow}, $\|e^{sA}\|\le e^{-\alpha s}$ and $\varphi^r_h$ is Lipschitz with $e^{\nu_r h}$. Lipschitz constants multiply under composition, and the Strang layer has two linear factors $e^{-\alpha h/2}$, which proves (i). For (ii), let $u=x-y$. Then $\|r(x+hr(x))-r(y+hr(y))\|\le\ell(1+h\ell)\|u\|$. Hence $\|\Phi^r_h(x)-\Phi^r_h(y)\|\le\|u\|\big(1+\tfrac{h\ell}2+\tfrac{h\ell}{2}(1+h\ell)\big)=(1+h\ell+\tfrac{(h\ell)^2}2)\|u\|\le e^{h\ell}\|u\|$. Composition with the linear factors completes the proof.\qed
\end{proof}

\begin{corollary}[Step-size restriction of monolithic schemes]\label{cor:stiff}
Let $r\equiv0$ and $A$ normal with eigenvalues $\lambda=-\kappa\pm i\omega$, $\kappa>0$. Explicit Euler applied to $\dot z=Az$ is non-expansive iff $|1+h\lambda|\le1$, i.e.\ $h\le2\kappa/(\kappa^2+\omega^2)$. Heun's method requires $|1+h\lambda+\tfrac{(h\lambda)^2}{2}|\le1$, which for real $\lambda$ means $h\le2/\kappa$. Split layers are non-expansive for all $h$ by Theorem~\ref{thm:stab}.
\end{corollary}
\begin{proof}
For normal $A$, $\|R(hA)\|=\max_\lambda|R(h\lambda)|$ for any polynomial $R$, and $|1+h\lambda|^2=(1-h\kappa)^2+h^2\omega^2\le1$ iff $h(\kappa^2+\omega^2)\le2\kappa$. The Heun condition is its stability function evaluated on the spectrum.\qed
\end{proof}

For the field used in Experiment~2, $\omega=3$ and $h=0.05$. Euler loses stability once $2\kappa/(\kappa^2+9)<0.05$, i.e.\ for $\kappa\gtrsim39.8$, and Heun at a similar threshold. This is exactly where the monolithic errors explode in Fig.~\ref{fig:stiff}.

\begin{theorem}[Gradient bounds]\label{thm:grad}
Let $z_{n+1}=\Psi_h(z_n;\theta)$ be a Lie or Strang layer with Heun residual. Assume $\|\partial_\theta r_\theta(z)\|\le G$ uniformly. Set $\beta=\ell-\alpha$, $\rho=e^{\beta h}$, and assume $h\ell\le1$. Then
\begin{align}
\Big\|\frac{\partial z_N}{\partial z_0}\Big\|&\le e^{\beta T},\label{eq:grad-state}\\
\Big\|\frac{\partial z_N}{\partial\theta}\Big\|&\le\tfrac32Gh\sum_{k=0}^{N-1}\rho^{N-1-k}\le
\begin{cases}\tfrac32G\,\frac{1-e^{\beta T}}{|\beta|}e^{|\beta|h}&\beta<0,\\ \tfrac32G\,T\,e^{\beta T}&\beta\ge0.\end{cases}\label{eq:grad-param}
\end{align}
In particular, for $\alpha>\ell$ both gradients remain bounded uniformly in $T$ and $N$, so they cannot explode, whatever the stiffness of $A$.
\end{theorem}
\begin{proof}
The Jacobian of a Lipschitz map is bounded by its Lipschitz constant, so $\|\partial_z\Psi_h\|\le\rho$ by Theorem~\ref{thm:stab}. The chain rule gives $\partial z_N/\partial z_0=\prod_n\partial_z\Psi_h(z_n)$, which proves \eqref{eq:grad-state}. For the parameters, $J_{n+1}=\partial_z\Psi_h(z_n)J_n+\partial_\theta\Psi_h(z_n)$ with $J_0=0$. For the Heun step, $\partial_\theta\Phi^r_h=\tfrac h2\big(\partial_\theta r(u)+\partial_\theta r(u+hk_1)+r'(u+hk_1)h\,\partial_\theta r(u)\big)$, which is bounded by $\tfrac h2G(2+h\ell)\le\tfrac32Gh$. The linear factors have norm $\le1$. Unrolling the recursion and summing the geometric series gives \eqref{eq:grad-param}.\qed
\end{proof}

\begin{proposition}[Exact discrete adjoint]\label{prop:adjoint}
Let $\mathcal L=\sum_n\ell_n(z_n)$. Backpropagation through the unrolled split layers computes $\nabla_\theta\mathcal L$ exactly via $\lambda_N=\nabla\ell_N(z_N)$,
\[\lambda_n=\partial_z\Psi_h(z_n)^\top\lambda_{n+1}+\nabla\ell_n(z_n),\qquad \nabla_\theta\mathcal L=\sum_{n=0}^{N-1}\partial_\theta\Psi_h(z_n)^\top\lambda_{n+1}.\] For the linear subflow the transposed Jacobian is the exponential $e^{sA^\top}$.
\end{proposition}
\begin{proof}
This is the chain rule for the composition $z_0\mapsto z_1\mapsto\dots$, and $\partial_z(e^{sA}z)=e^{sA}$.\qed
\end{proof}
In contrast to continuous adjoints \cite{chen2018}, the discrete adjoint introduces no additional discretisation error in the gradient \cite{gholami2019}. The price is memory proportional to $N$, which the next result removes.

\begin{theorem}[Invertibility and reconstruction]\label{thm:rev}
Let $q:=h\ell(1+h\ell/2)<1$. Then the Heun residual map $\Phi^r_h$ is a bi-Lipschitz homeomorphism of $\R^d$. For any $x$, the iteration $y^{(j+1)}=x-\tfrac h2\big(r(y^{(j)})+r(y^{(j)}+hr(y^{(j)}))\big)$ converges to $(\Phi^r_h)^{-1}(x)$ with $\|y^{(j)}-y^*\|\le q^j\|y^{(0)}-y^*\|$. Consequently, Lie and Strang layers are invertible with
$(\Psi^{\Str}_h)^{-1}=e^{-\frac h2A}\circ(\Phi^r_h)^{-1}\circ e^{-\frac h2A}$,
and the states $z_{N-1},\dots,z_0$ can be reconstructed from $z_N$ during the backward pass with $O(1)$ memory.
\end{theorem}
\begin{proof}
$\Phi^r_h(y)=x$ is equivalent to the fixed-point equation $y=T_x(y):=x-\tfrac h2(r(y)+r(y+hr(y)))$. As in Theorem~\ref{thm:stab}, $T_x$ has Lipschitz constant $\tfrac h2(\ell+\ell(1+h\ell))=q<1$. Banach's fixed-point theorem gives existence, uniqueness and the linear convergence rate. The inverse is Lipschitz because $\|\Phi^r_h(y_1)-\Phi^r_h(y_2)\|\ge(1-q)\|y_1-y_2\|$ (reverse triangle inequality). The matrix exponential is invertible with inverse $e^{-sA}$.\qed
\end{proof}

%=====================================================================
\section{Approximation and What the Network Learns}\label{sec:learning}
%=====================================================================
\begin{theorem}[Universal approximation by Split Neural ODEs]\label{thm:uat}
Let $f(z)=Az+g(z)$ with $g$ locally Lipschitz, let $K\subset\R^d$ be compact and $T>0$, and assume that the flow of $f$ exists on $[0,T]$ for all $z_0\in K$. For every $\varepsilon>0$ there exist a one-hidden-layer $\tanh$ network $r_\theta$ and $h_0>0$ with the following property. For all $h=T/N\le h_0$, the Lie and Strang Split Neural ODEs (exact or Heun residual) with linear part $A$ and residual $r_\theta$ satisfy
\[
\sup_{z_0\in K}\max_{0\le n\le N}\|z_n-\varphi^f_{t_n}(z_0)\|\le\varepsilon.
\]
\end{theorem}
\begin{proof}
Let $\mathcal K=\{\varphi^f_t(z_0):z_0\in K,t\in[0,T]\}$, which is compact, and let $\mathcal K_1$ be its closed $1$-neighbourhood. Let $L$ be a Lipschitz constant of $f$ on $\mathcal K_1$. By the universal approximation theorem \cite{cybenko1989,hornik1991}, for $\delta>0$ there is a $\tanh$ network $r$ with $\sup_{\mathcal K_1}\|r-g\|\le\delta$. Since $r$ is smooth, $\tilde f=Az+r$ satisfies the hypotheses of Sect.~\ref{sec:accuracy} on $\mathcal K_1$.

\emph{Step 1 (model error).} While $\tilde z(t)=\varphi^{\tilde f}_t(z_0)$ stays in $\mathcal K_1$, $e(t)=\tilde z(t)-z(t)$ satisfies $\|\dot e\|\le L\|e\|+\delta$. Gronwall's lemma gives $\|e(t)\|\le\delta(e^{Lt}-1)/L=:\delta c_T$. Choose $\delta$ with $\delta c_T\le\min(\varepsilon/2,1/2)$. A continuity argument shows that $\tilde z$ never leaves the $\tfrac12$-neighbourhood of $\mathcal K$.

\emph{Step 2 (discretisation error).} Theorems~\ref{thm:local} and \ref{thm:global}, applied to $\tilde f$ on $\mathcal K_1$, give $\|z_n-\tilde z(t_n)\|\le C_rh^p c_T$ with $p\in\{1,2\}$, as long as the numerical states remain in $\mathcal K_1$. Choose $h_0$ with $C_rh_0^pc_T\le\min(\varepsilon/2,1/2)$. By induction over $n$, the numerical states stay within distance $1$ of $\mathcal K$, which justifies the estimate.

The triangle inequality gives the result.\qed
\end{proof}

\begin{remark}
The same proof applies to monolithic schemes with $f$ fully learned. The difference lies in the constants. For split layers, $C_r$ depends on commutators of $A$ with $r$ and on derivatives of $r$, but not on $\|A\|^{p+1}$. The step size needed to reach accuracy $\varepsilon$ is therefore not dictated by the stiffness of the linear part (Corollary~\ref{cor:stiff}).
\end{remark}

Theorem~\ref{thm:uat} is an existence result. In practice the network is fitted to data sampled at a fixed step $h$, and it then learns a \emph{modified} vector field that compensates the discretisation error. The next theorem quantifies this effect.

\begin{theorem}[Modified residuals and step-size transfer]\label{thm:modified}
Let $f=Az+g$ be smooth and suppose the model reproduces the exact flow map on the training grid, $\Psi_h[r]=\varphi^f_h$ on $K$.
\begin{enumerate}
\item[(i)] For the monolithic Euler model $z+hr(z)$ (with $r$ representing the full field), $r=f+\tfrac h2f'f+O(h^2)$.
\item[(ii)] For the matched-prior Euler model $z+h(Az+r(z))$, $r=g+\tfrac h2f'f+O(h^2)$.
\item[(iii)] For the Strang layer with exact residual flow, $r=g+O(h^2)$.
\end{enumerate}
If the trained model is then evaluated with step $h'\neq h$, the global error on $[0,T]$ is $O(|h-h'|)$ in cases (i) and (ii) and $O(h^2+h'^2)$ in case (iii).
\end{theorem}
\begin{proof}
(i) From $z+hr(z)=\varphi_h(z)=z+hf+\tfrac{h^2}{2}f'f+O(h^3)$, divide by $h$. (ii) is identical after subtracting $Az$. (iii) Write $r=g+\eta$. The Strang layer is a smooth function of $\eta$ with $\partial_\eta\Psi^{\Str}_h[g]=h\,e^{\frac h2A}(\cdot)+O(h^2)$, which is invertible for small $h$. By Theorem~\ref{thm:local}, $\Psi^{\Str}_h[g]-\varphi_h=O(h^3)$. The implicit function theorem therefore yields a solution $\eta=O(h^3)/h=O(h^2)$ of $\Psi^{\Str}_h[g+\eta]=\varphi_h$.

For the transfer statement, case (i) evaluated at $h'$ is Euler for the field $f+\tfrac h2f'f$. Its local error relative to $\varphi_{h'}$ is $\tfrac{h'}{2}\cdot h'f'f-\tfrac{h}{2}h'f'f+O(h'^3+h^2h')=\tfrac{h'(h'-h)}{2}f'f+\dots$, so the global error is $O(|h-h'|)$ by Theorem~\ref{thm:global}; case (ii) is analogous. In case (iii), the evaluated model is a second-order method for $\dot z=Az+g+O(h^2)$, with global error $O(h'^2)+O(h^2)$ by Theorem~\ref{thm:global} and Gronwall.\qed
\end{proof}

Theorem~\ref{thm:modified} makes the observation of Ott et al.~\cite{ott2021} quantitative. A model trained with a first-order unsplit scheme encodes the training step size in its weights. A Strang model learns the true residual up to $O(h^2)$, so its vector field can be integrated at other resolutions. The same argument shows that a Heun model learns $r=g+O(h^2)$ but with a constant that contains $\|A\|^3$; the split model's constant depends only on commutators. Experiment~3 tests exactly this prediction.

%=====================================================================
\section{Stochastic Extension: Split Neural SDEs}\label{sec:sde}
%=====================================================================
Consider the It\^o SDE $dZ_t=\big(AZ_t+r_\theta(Z_t)\big)dt+\sigma(Z_t)\,dW_t$ and denote by $N_{h,\Delta W}$ the (exact or approximate) flow of the diffusion part $dY=\sigma(Y)dW$ driven by the increment $\Delta W_n=W_{t_{n+1}}-W_{t_n}$. The stochastic Lie and Strang layers are
\begin{equation}\label{eq:sde-layers}
\Psi^{\Lie}=N_{h,\Delta W}\circ\Phi^r_h\circ e^{hA},\qquad
\Psi^{\Str}=e^{\frac h2A}\circ\Phi^r_{h/2}\circ N_{h,\Delta W}\circ\Phi^r_{h/2}\circ e^{\frac h2A}.
\end{equation}
For additive noise, $N_{h,\Delta W}(y)=y+\sigma\Delta W$ exactly. For scalar or diagonal geometric noise $dY=\sigma Y\,dW$ (the geometric family of Oh et al.~\cite{oh2024}), the exact flow is $N_{h,\Delta W}(y)=y\exp(-\tfrac12\sigma^2h+\sigma\Delta W)$; linear-noise diffusions are treated analogously. Pathwise comparisons always use the same $\Delta W_n$ for all methods.

\paragraph{Weak order.}
Let $\mathcal A\phi=(Az+r)\cdot\nabla\phi$ and $\mathcal B\phi=\tfrac12\operatorname{tr}(\sigma\sigma^\top\nabla^2\phi)$ be the drift and diffusion generators, and $P_h=e^{h(\mathcal A+\mathcal B)}$ the transition semigroup. With subflows that are exact in law, $\E\phi(\Psi^{\Lie}(z))=(e^{h\mathcal A}e^{h\mathcal B}\phi)(z)$. Formally, the Baker--Campbell--Hausdorff formula yields a local weak defect $\tfrac{h^2}{2}[\mathcal A,\mathcal B]\phi+O(h^3)$ for Lie and $O(h^3)$ for the symmetric composition. Under smoothness and moment conditions this gives weak orders one and two \cite{talay1990,ninomiya2008,leimkuhler2013,milstein2004}. We do not reprove the general statement. Instead we give exact results for the linear model problems used in the experiments; for them all quantities are available in closed form.

\begin{theorem}[Ornstein--Uhlenbeck: exact discrete moments]\label{thm:ou}
Let $dZ=-\lambda(Z-m)dt+\sigma dW$ with $\lambda>0$, and set $x=\lambda h$. With exact drift flow, the Lie and Strang splittings propagate the mean exactly. Their variances obey $V_{n+1}=cV_n+q$ with
\[
\begin{array}{lll}
\text{EM: }&c=(1-x)^2,&q=\sigma^2h;\\
\text{Lie: }&c=e^{-2x},&q=\sigma^2h;\\
\text{Strang: }&c=e^{-2x},&q=e^{-x}\sigma^2h.
\end{array}
\]
The stationary variances relative to the exact value $v_\infty=\sigma^2/(2\lambda)$ are
\begin{equation}\label{eq:ou-stat}
\begin{gathered}
\frac{v_\infty^{\mathrm{EM}}}{v_\infty}=\frac{1}{1-x/2}\ (x<2),\qquad
\frac{v_\infty^{\Lie}}{v_\infty}=\frac{2x}{1-e^{-2x}}=1+x+O(x^2),\\
\frac{v_\infty^{\Str}}{v_\infty}=\frac{x}{\sinh x}=1-\frac{x^2}{6}+O(x^4).
\end{gathered}
\end{equation}
Hence the stationary variance has weak order one for EM and Lie and order two for Strang. EM is mean-square unstable for $x>2$, whereas both splittings are mean-square stable for every $h>0$.
\end{theorem}
\begin{proof}
For EM, $Z_{n+1}-m=(1-x)(Z_n-m)+\sigma\Delta W_n$. For Lie, $Z_{n+1}-m=e^{-x}(Z_n-m)+\sigma\Delta W_n$. For Strang, $Z_{n+1}-m=e^{-x/2}\big(e^{-x/2}(Z_n-m)+\sigma\Delta W_n\big)=e^{-x}(Z_n-m)+e^{-x/2}\sigma\Delta W_n$. The exact flow satisfies $\E Z_{t+h}-m=e^{-x}(\E Z_t-m)$, so both splittings reproduce the mean. Since $\Delta W_n$ is independent of $Z_n$ with variance $h$, the variance recursions follow. Their fixed points $v=q/(1-c)$ give \eqref{eq:ou-stat}: $\sigma^2h/(1-(1-x)^2)=\sigma^2/(\lambda(2-x))$, $\sigma^2h/(1-e^{-2x})$ and $\sigma^2he^{-x}/(1-e^{-2x})=\sigma^2h/(2\sinh x)$. Expanding $x/\sinh x$ and $2x/(1-e^{-2x})$ gives the orders. Mean-square stability holds iff $c<1$, which for EM is $|1-x|<1$.\qed
\end{proof}

\begin{proposition}[Mean-square contraction with geometric noise]\label{prop:ms}
Let $d=1$, $dZ=(-\alpha Z+r(Z))dt+\sigma Z\,dW$ with $r$ Lipschitz with constant $\ell$, and use the exact geometric noise flow in \eqref{eq:sde-layers}. For two solutions driven by the same Brownian increments (synchronous coupling) and Heun residual,
\[
\E|Z_N^x-Z_N^y|^2\le e^{(2\ell-2\alpha+\sigma^2)T}|x-y|^2.
\]
Hence the layers are mean-square contractive if $2(\alpha-\ell)>\sigma^2$. For $r=0$ this is exactly the mean-square stability condition $2\alpha>\sigma^2$ of the continuous problem \cite{higham2000}, so no restriction on $h$ appears.
\end{proposition}
\begin{proof}
The drift parts are deterministic and Lipschitz with constant $e^{(\ell-\alpha)h}$ (Theorem~\ref{thm:stab}). For the noise step, $N(x')-N(y')=(x'-y')\,\xi$ with $\xi=\exp(-\tfrac12\sigma^2h+\sigma\Delta W)$, and $\E\xi^2=e^{-\sigma^2h}\E e^{2\sigma\Delta W}=e^{\sigma^2h}$. Let $\mathcal F_n$ be the $\sigma$-algebra generated by the increments up to $t_n$. Since $\xi$ is independent of $\mathcal F_n$ and the pre-noise states are $\mathcal F_n$-measurable, the tower property gives $\E[|Z^x_{n+1}-Z^y_{n+1}|^2\,|\,\mathcal F_n]\le e^{2(\ell-\alpha)h}e^{\sigma^2h}|Z^x_n-Z^y_n|^2$. Iterating over $n$ proves the claim; the Strang case is identical.\qed
\end{proof}

\begin{proposition}[Positivity]\label{prop:pos}
For $dZ=\mu Zdt+\sigma ZdW$ with $Z_0>0$, the Lie and Strang splittings with exact subflows satisfy $Z_n>0$ almost surely for all $n$; in fact they are exact. One Euler--Maruyama step changes sign with probability $\Phi\big(-(1+\mu h)/(\sigma\sqrt h)\big)>0$, where $\Phi$ is the standard normal distribution function.
\end{proposition}
\begin{proof}
Both subflows multiply by positive factors $e^{\mu s}$ and $\exp(-\tfrac12\sigma^2h+\sigma\Delta W)$. Their generators commute, so the composition reproduces $Z_{t_{n+1}}=Z_{t_n}\exp((\mu-\tfrac12\sigma^2)h+\sigma\Delta W_n)$. Euler--Maruyama gives $Z_{n+1}=Z_n(1+\mu h+\sigma\Delta W_n)$, which is negative iff $\Delta W_n/\sqrt h<-(1+\mu h)/(\sigma\sqrt h)$.\qed
\end{proof}

\begin{proposition}[Noise placement and pathwise error]\label{prop:noise}
Let $dZ=AZ\,dt+\sigma\,dW$ with additive noise. The local mean-square error of one step, with exact drift and the same increment, is
\[
\E\Big\|\int_0^h e^{A(h-s)}\sigma dW_s-M\sigma\Delta W\Big\|^2=\int_0^h\|(e^{A(h-s)}-M)\sigma\|_F^2\,ds,
\]
with $M=I$ for Lie (and, to leading order, for Euler--Maruyama) and $M=e^{\frac h2A}$ for Strang. This equals $\tfrac{h^3}{3}\|A\sigma\|_F^2+O(h^4)$ for $M=I$ and $\tfrac{h^3}{12}\|A\sigma\|_F^2+O(h^4)$ for $M=e^{\frac h2A}$. Hence the Strang placement reduces the leading local pathwise RMS error by a factor of two. Since local errors accumulate with the same propagator, the same factor appears in the leading global strong error.
\end{proposition}
\begin{proof}
The exact solution is $Z_{t+h}=e^{hA}Z_t+\int_0^he^{A(h-s)}\sigma\,dW_s$, and we have $M\sigma\Delta W=\int_0^hM\sigma\,dW_s$. The It\^o isometry gives the integral formula.
Now $e^{A(h-s)}-I=A(h-s)+O(h^2)$ and $\int_0^h(h-s)^2\,ds=h^3/3$, while
$e^{A(h-s)}-e^{\frac h2A}=A(\tfrac h2-s)+O(h^2)$ and $\int_0^h(\tfrac h2-s)^2\,ds=h^3/12$.\qed
\end{proof}

%=====================================================================
\section{Numerical Experiments}\label{sec:exp}
%=====================================================================
\subsection{Setup and protocol}\label{sec:setup}
All experiments are implemented in Python with NumPy only; the code is in the accompanying repository \cite{geiser2026_2}. Gradients come from a small reverse-mode automatic differentiation module written for this study. Against central finite differences it has a maximal relative error of $3.1\times10^{-7}$, over the Euler, Heun, Lie, Strang and learned-$A$ architectures and the stochastic Strang layer. The neural experiments share one protocol. The residual network is $2\to32\to2$ with $\tanh$ activation (162 parameters), trained with Adam \cite{kingma2015} (learning rate $2\times10^{-3}$, batch size $48$, gradient-norm clipping at $10$) on the mean squared error over all states of the training trajectories. There are 192 training and 64 test trajectories, and seeds control initialisation, data and mini-batches. The neural experiments use the nonlinear spiral field
\begin{equation}\label{eq:spiral}
f(z)=Az+\tanh(Wz),\qquad A=\begin{pmatrix}-2&-3\\3&-2\end{pmatrix},\quad W=\begin{pmatrix}0.5&-0.2\\0.1&0.4\end{pmatrix},
\end{equation}
with $z_0=0.7\xi$, $\xi\sim\mathcal N(0,I)$, and reference trajectories from RK4 with 20 substeps per coarse step (Euler--Maruyama with 20 substeps in the stochastic case). We compare seven models (Sect.~\ref{sec:arch}):
\emph{Mono-Euler} and \emph{Mono-Heun}, in which the network learns the full field;
\emph{Prior-Euler} and \emph{Prior-Heun}, unsplit schemes for $Az+r_\theta(z)$ with the known $A$;
\emph{Lie} and \emph{Strang} layers with the known $A$ and Heun residual;
and \emph{Strang-learned $A$}, with $A$ parametrised by Lemma~\ref{lem:param} ($\varepsilon=0.05$, 4 extra parameters) and no prior knowledge.
Prior-Heun and Strang have the same information, parameters and order, and the same number of network evaluations per step. Their comparison therefore isolates the numerical composition.

\subsection{Experiment 1: convergence orders, commutators and reversibility}\label{sec:exp1}
\begin{figure}[t]\centering
\includegraphics[width=\linewidth]{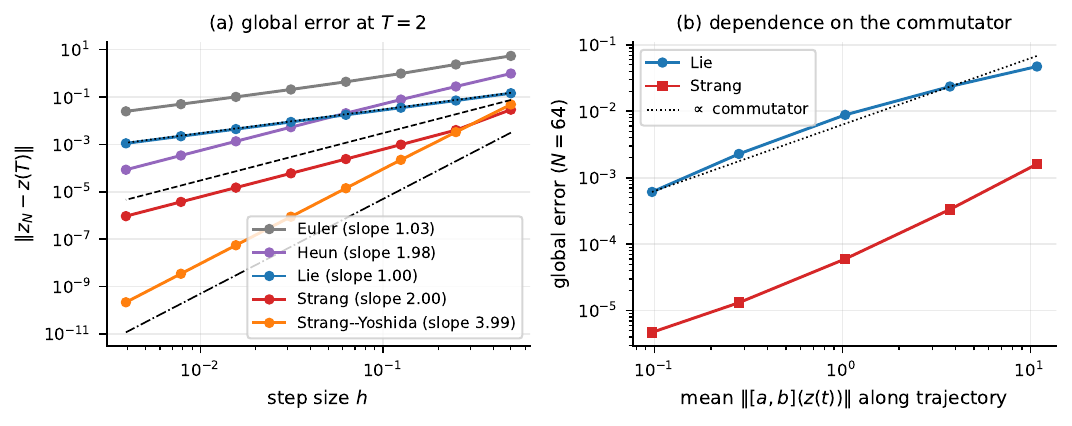}
\caption{Experiment 1. (a) Global error versus step size; dotted, dashed and dash-dotted lines indicate orders 1, 2 and 4. (b) Lie and Strang errors at $N=64$ versus the mean norm of the Lie bracket $[a,b]$ along the trajectory, for $\epsilon\in\{0.25,\dots,4\}$.}\label{fig:exp1}
\end{figure}

We integrate $\dot z=A_1z+\epsilon\tanh(W_1z)$ with $A_1=\begin{pmatrix}-0.5&-2\\2&-0.5\end{pmatrix}$, $W_1=\begin{pmatrix}1&-0.5\\0.5&1\end{pmatrix}$, $z_0=(1,0.5)$, $T=2$, using exact subflows (the nonlinear subflow is resolved by 20 RK4 substeps). The reference uses 40{,}000 RK4 steps. Table~\ref{tab:exp1} and Fig.~\ref{fig:exp1}(a) give the global errors for $\epsilon=1$. The observed orders are $1.03$ (Euler), $1.98$ (Heun), $1.00$ (Lie), $2.00$ (Strang) and $3.99$ (triple jump), confirming Theorems~\ref{thm:local}, \ref{thm:yoshida} and \ref{thm:global}. Strang is about two orders of magnitude more accurate than Lie at equal $N$, and the triple jump reaches $10^{-10}$ with $N=128$.

\begin{table}[t]\centering\scriptsize
\caption{Experiment 1: global error $\|z_N-z(2)\|$ and observed orders (least-squares slopes over the asymptotic range).}\label{tab:exp1}
\begin{tabular}{rccccc}\toprule
$N$ & Euler & Heun & Lie & Strang & Strang--Yoshida\\\midrule
4 & $5.43\times10^{0}$ & $9.77\times10^{-1}$ & $1.44\times10^{-1}$ & $2.93\times10^{-2}$ & $4.84\times10^{-2}$\\
8 & $2.37\times10^{0}$ & $2.78\times10^{-1}$ & $7.09\times10^{-2}$ & $4.02\times10^{-3}$ & $3.29\times10^{-3}$\\
16 & $9.77\times10^{-1}$ & $7.77\times10^{-2}$ & $3.53\times10^{-2}$ & $9.77\times10^{-4}$ & $2.22\times10^{-4}$\\
32 & $4.39\times10^{-1}$ & $2.06\times10^{-2}$ & $1.77\times10^{-2}$ & $2.40\times10^{-4}$ & $1.41\times10^{-5}$\\
64 & $2.08\times10^{-1}$ & $5.31\times10^{-3}$ & $8.83\times10^{-3}$ & $5.99\times10^{-5}$ & $8.84\times10^{-7}$\\
128 & $1.01\times10^{-1}$ & $1.35\times10^{-3}$ & $4.42\times10^{-3}$ & $1.50\times10^{-5}$ & $5.53\times10^{-8}$\\
256 & $4.99\times10^{-2}$ & $3.39\times10^{-4}$ & $2.21\times10^{-3}$ & $3.74\times10^{-6}$ & $3.46\times10^{-9}$\\
512 & $2.48\times10^{-2}$ & $8.51\times10^{-5}$ & $1.10\times10^{-3}$ & $9.34\times10^{-7}$ & $2.16\times10^{-10}$\\
\midrule observed order & 1.03 & 1.98 & 1.00 & 2.00 & 3.99\\
\bottomrule\end{tabular}

\end{table}

Figure~\ref{fig:exp1}(b) varies the nonlinearity amplitude $\epsilon$. The time-averaged bracket norm $\|[a,b](z(t))\|$ grows from $0.097$ to $10.8$, and the Lie error at $N=64$ grows from $6.1\times10^{-4}$ to $4.7\times10^{-2}$, nearly proportionally for small brackets as predicted by \eqref{eq:lie-local}. It grows sublinearly once higher-order terms become relevant. The Strang error is two to three orders of magnitude smaller over the whole range.

\emph{Reversibility.} For a randomly initialised Strang Split Neural ODE ($h=0.05$, $N=40$, 16 initial states), we reconstructed $z_0$ from $z_N$ by the inverse composition of Theorem~\ref{thm:rev}. The maximal reconstruction error was $1.2\times10^{-15}$, with on average 14 fixed-point iterations per step to reach tolerance $10^{-15}$. Memory-free backpropagation is therefore numerically feasible.

\subsection{Experiment 2: stiffness}\label{sec:exp2}
\begin{figure}[t]\centering
\includegraphics[width=0.62\linewidth]{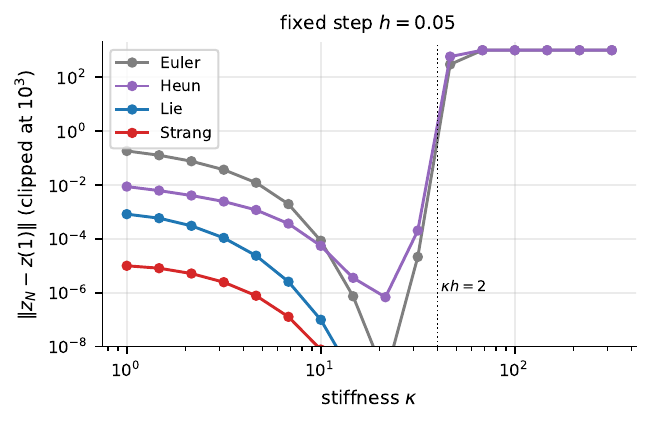}
\caption{Experiment 2: error at $T=1$ with fixed $h=0.05$ versus stiffness $\kappa$. The dotted line marks $\kappa h=2$; values are clipped at $10^3$.}\label{fig:stiff}
\end{figure}

We use $A_\kappa=\begin{pmatrix}-\kappa&-3\\3&-\kappa\end{pmatrix}$ in \eqref{eq:spiral}, $h=0.05$ and $T=1$, and vary $\kappa\in[1,316]$. Figure~\ref{fig:stiff} shows the fixed-step errors for the known vector field. As predicted by Corollary~\ref{cor:stiff}, Euler and Heun are accurate up to $\kappa\approx32$ and explode beyond the threshold $\kappa\approx40$, reaching errors of $3\times10^{23}$ (Euler) and $8\times10^{40}$ (Heun) at $\kappa=316$. The Lie and Strang errors decrease monotonically with $\kappa$ (Theorem~\ref{thm:stab}). For large $\kappa$ the exact solution itself is negligible, so the relevant observation is the absence of instability rather than the size of the absolute error.

We then trained all models on data generated with $\kappa\in\{2,10,40\}$ (three seeds, 400 epochs, $z_0\sim\mathcal N(0,I)$, $N=20$); Table~\ref{tab:exp2} reports the results. For $\kappa=2$ all prior-based models reach $10^{-3}$ and the mono models stay near $5\times10^{-2}$. At $\kappa=10$ the split models are already three to twenty times more accurate than Prior-Heun and Prior-Euler. At $\kappa=40$ ($\kappa h=2$) the unsplit models, even with the exact prior $A_\kappa$, have errors of $0.14$--$0.18$, comparable to the RMS of the data. The schemes are at the edge of stability and the network cannot compensate. The Lie and Strang models reach errors below $10^{-5}$. No training run diverged, owing to the clipping, but the unsplit models converged to poor solutions. This experiment shows the practical value of Theorem~\ref{thm:stab}: splitting with an exact linear flow removes the step-size restriction that the stiffness would otherwise impose on training.

\begin{table}[t]\centering\scriptsize
\caption{Experiment 2: held-out path RMSE (mean $\pm$ std over 3 seeds) when learning from stiff data with fixed $h=0.05$.}\label{tab:exp2}
\begin{tabular}{lccc}\toprule
Model & $\kappa=2$ ($\kappa h=0.1$) & $\kappa=10$ ($\kappa h=0.5$) & $\kappa=40$ ($\kappa h=2$)\\\midrule
Mono-Euler & $4.6\times10^{-2}$ $\pm$ $4.4\times10^{-3}$ & $5.1\times10^{-2}$ $\pm$ $2.4\times10^{-3}$ & $1.1\times10^{-1}$ $\pm$ $7.2\times10^{-3}$\\
Mono-Heun & $4.7\times10^{-2}$ $\pm$ $4.4\times10^{-3}$ & $4.7\times10^{-2}$ $\pm$ $9.4\times10^{-4}$ & $1.4\times10^{-1}$ $\pm$ $6.1\times10^{-3}$\\
Prior-Euler & $1.4\times10^{-3}$ $\pm$ $2.6\times10^{-4}$ & $2.6\times10^{-3}$ $\pm$ $1.1\times10^{-4}$ & $1.8\times10^{-1}$ $\pm$ $6.3\times10^{-3}$\\
Prior-Heun & $1.0\times10^{-3}$ $\pm$ $5.5\times10^{-5}$ & $3.2\times10^{-4}$ $\pm$ $5.4\times10^{-5}$ & $1.4\times10^{-1}$ $\pm$ $5.4\times10^{-3}$\\
Lie & $9.7\times10^{-4}$ $\pm$ $6.8\times10^{-5}$ & $1.2\times10^{-4}$ $\pm$ $3.6\times10^{-5}$ & $1.9\times10^{-5}$ $\pm$ $4.6\times10^{-6}$\\
Strang & $9.8\times10^{-4}$ $\pm$ $7.2\times10^{-5}$ & $1.2\times10^{-4}$ $\pm$ $2.7\times10^{-5}$ & $1.6\times10^{-5}$ $\pm$ $7.8\times10^{-6}$\\
\midrule RMS of test data & 0.5282 & 0.1768 & 0.0313\\
\bottomrule\end{tabular}

\end{table}

\subsection{Experiment 3: learning, extrapolation and step-size transfer}\label{sec:exp3}
\begin{figure}[t]\centering
\includegraphics[width=\linewidth]{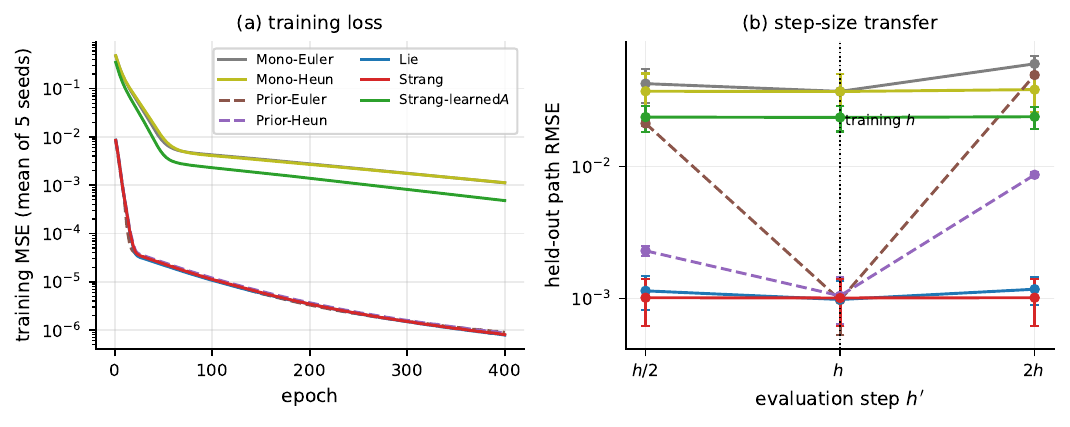}
\caption{Experiment 3. (a) Mean training loss; the four prior-based models overlap. (b) Held-out RMSE when the trained model is evaluated with step $h'$ (mean $\pm$ std of 5 seeds).}\label{fig:exp3}
\end{figure}

We trained the seven models on \eqref{eq:spiral} with $T=1$, $N=20$ ($h=0.05$) for 400 epochs and five seeds. Evaluation uses held-out initial states on the training grid, on the extended horizon $[0,3T]$, and with step sizes $h/2$ and $2h$ (Table~\ref{tab:exp3}, Fig.~\ref{fig:exp3}).

\begin{table}[t]\centering\scriptsize
\caption{Experiment 3: held-out RMSE (mean $\pm$ std, 5 seeds). Training used $h=0.05$; the last two columns evaluate the trained models with other step sizes.}\label{tab:exp3}
\resizebox{\linewidth}{!}{\begin{tabular}{lccccc}\toprule
Model & \#par. & Path RMSE ($h$) & Extrap.\ RMSE ($3T$) & RMSE at $h/2$ & RMSE at $2h$\\\midrule
Mono-Euler & 162 & $3.7\times10^{-2}$ $\pm$ $1.3\times10^{-2}$ & $2.5\times10^{-2}$ $\pm$ $7.6\times10^{-3}$ & $4.2\times10^{-2}$ $\pm$ $1.2\times10^{-2}$ & $6.0\times10^{-2}$ $\pm$ $9.1\times10^{-3}$\\
Mono-Heun & 162 & $3.7\times10^{-2}$ $\pm$ $1.3\times10^{-2}$ & $2.5\times10^{-2}$ $\pm$ $7.5\times10^{-3}$ & $3.7\times10^{-2}$ $\pm$ $1.3\times10^{-2}$ & $3.8\times10^{-2}$ $\pm$ $1.2\times10^{-2}$\\
Prior-Euler & 162 & $9.7\times10^{-4}$ $\pm$ $4.5\times10^{-4}$ & $6.1\times10^{-4}$ $\pm$ $2.7\times10^{-4}$ & $2.1\times10^{-2}$ $\pm$ $8.3\times10^{-4}$ & $4.9\times10^{-2}$ $\pm$ $1.9\times10^{-3}$\\
Prior-Heun & 162 & $1.0\times10^{-3}$ $\pm$ $4.0\times10^{-4}$ & $6.5\times10^{-4}$ $\pm$ $2.5\times10^{-4}$ & $2.3\times10^{-3}$ $\pm$ $1.8\times10^{-4}$ & $8.6\times10^{-3}$ $\pm$ $3.8\times10^{-4}$\\
Lie & 162 & $9.8\times10^{-4}$ $\pm$ $3.7\times10^{-4}$ & $6.1\times10^{-4}$ $\pm$ $2.2\times10^{-4}$ & $1.1\times10^{-3}$ $\pm$ $3.3\times10^{-4}$ & $1.2\times10^{-3}$ $\pm$ $2.8\times10^{-4}$\\
Strang & 162 & $1.0\times10^{-3}$ $\pm$ $3.9\times10^{-4}$ & $6.3\times10^{-4}$ $\pm$ $2.4\times10^{-4}$ & $1.0\times10^{-3}$ $\pm$ $3.9\times10^{-4}$ & $1.0\times10^{-3}$ $\pm$ $4.0\times10^{-4}$\\
Strang-learned $A$ & 166 & $2.3\times10^{-2}$ $\pm$ $5.1\times10^{-3}$ & $1.6\times10^{-2}$ $\pm$ $2.4\times10^{-3}$ & $2.4\times10^{-2}$ $\pm$ $5.3\times10^{-3}$ & $2.4\times10^{-2}$ $\pm$ $4.5\times10^{-3}$\\
\bottomrule\end{tabular}
}
\end{table}

Three findings stand out. First, on the training grid all four prior-based models reach the same path RMSE of $1.0\times10^{-3}$. Prior knowledge, not splitting, is responsible for the 37-fold improvement over the mono models ($3.7\times10^{-2}$). This answers the main open question of our preliminary study \cite{geiser2026sde}, where no matched-prior baseline was available. Second, extrapolation to $[0,3T]$ is stable for all models because the dynamics is dissipative, and the ranking is preserved. Third, the step-size transfer behaves exactly as predicted by Theorem~\ref{thm:modified}. Prior-Euler degrades by factors of $21$ ($h/2$) and $49$ ($2h$), Prior-Heun by $2.3$ and $8.6$. Lie and Strang change by at most $20\%$ and $0\%$, respectively: Strang has $1.0\times10^{-3}$ at all three step sizes. The fixed-step unsplit models have absorbed their discretisation error into the weights, while the split models have learned a residual that is a genuine, resolution-independent vector field. Strang with a learned contractive $A$ (no prior) is $1.6$ times more accurate than the mono models and transfers across step sizes as well as the split models. It does not reach the accuracy of the models that know $A$, but it trains reliably and is contractive by construction.

\subsection{Experiment 4: sparse and irregular observations}\label{sec:exp4}
\begin{figure}[t]\centering
\includegraphics[width=0.62\linewidth]{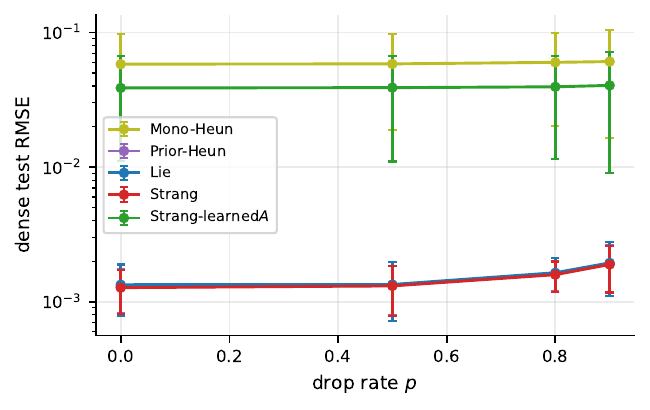}
\caption{Experiment 4: dense test RMSE versus drop rate $p$ (mean $\pm$ std, 3 seeds).}\label{fig:exp4}
\end{figure}

Following the motivation of irregular time series \cite{rubanova2019,kidger2020,oh2024}, we observed each training trajectory on a random subset of the grid $t_n=0.05n$, $n=1,\dots,40$ ($T=2$). Each point is dropped independently with probability $p\in\{0,0.5,0.8,0.9\}$, and observations carry Gaussian noise of standard deviation $0.01$. The loss is masked to the observed points, and evaluation uses the dense, noise-free test grid (three seeds, 300 epochs). Table~\ref{tab:exp4} and Fig.~\ref{fig:exp4} show the results.

\begin{table}[t]\centering\scriptsize
\caption{Experiment 4: dense held-out RMSE (mean $\pm$ std, 3 seeds) for training with drop rate $p$ (on average $40(1-p)$ noisy observations per trajectory).}\label{tab:exp4}
\begin{tabular}{lcccc}\toprule
Model & $p=0$ & $p=0.5$ & $p=0.8$ & $p=0.9$\\\midrule
Mono-Heun & 0.0582 $\pm$ 0.0397 & 0.0584 $\pm$ 0.0394 & 0.0600 $\pm$ 0.0397 & 0.0608 $\pm$ 0.0443\\
Prior-Heun & 0.0013 $\pm$ 0.0005 & 0.0013 $\pm$ 0.0005 & 0.0016 $\pm$ 0.0004 & 0.0019 $\pm$ 0.0007\\
Lie & 0.0013 $\pm$ 0.0006 & 0.0013 $\pm$ 0.0006 & 0.0016 $\pm$ 0.0005 & 0.0019 $\pm$ 0.0008\\
Strang & 0.0013 $\pm$ 0.0005 & 0.0013 $\pm$ 0.0005 & 0.0016 $\pm$ 0.0004 & 0.0019 $\pm$ 0.0007\\
Strang-learned $A$ & 0.0387 $\pm$ 0.0277 & 0.0389 $\pm$ 0.0279 & 0.0395 $\pm$ 0.0279 & 0.0404 $\pm$ 0.0313\\
\bottomrule\end{tabular}

\end{table}

With prior knowledge, sparse observations have a remarkably mild effect. Dropping $90\%$ of the observations (four noisy points per trajectory on average) only increases the dense RMSE of the prior-based models from $1.3\times10^{-3}$ to $1.9\times10^{-3}$. The reason is that the models integrate on the fixed latent grid regardless of the observation pattern, and the known linear part constrains the dynamics between observations. The mono models remain at about $0.06$ with large seed-to-seed variance, and the learned-$A$ Strang model at about $0.04$. Prior-Heun, Lie and Strang are indistinguishable here. The problem is non-stiff and evaluated at the training resolution, which is exactly the regime where Theorem~\ref{thm:modified} predicts no advantage for splitting. The benefit of splitting for irregular data therefore lies in robustness to stiffness and to changes of resolution, not in accuracy at a fixed resolution.

\subsection{Experiment 5: stochastic splitting with known coefficients}\label{sec:exp5}
\begin{figure}[t]\centering
\includegraphics[width=\linewidth]{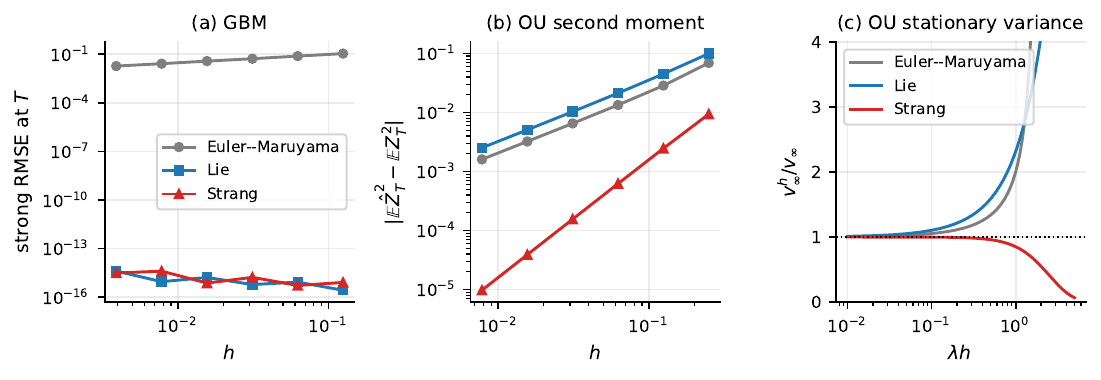}
\caption{Experiment 5. (a) GBM strong error. (b) OU second-moment bias from the exact discrete moment recursions (no Monte Carlo noise). (c) Ratio of discrete to exact stationary OU variance versus $\lambda h$, from \eqref{eq:ou-stat}; Euler--Maruyama has no stationary variance for $\lambda h\ge2$.}\label{fig:exp5}
\end{figure}

We test the stochastic theory of Sect.~\ref{sec:sde} with 20{,}000 coupled paths.
\emph{GBM} ($\mu=-0.4$, $\sigma=0.7$, $T=1$): the drift and noise generators commute, so both splittings reproduce the exact solution to roundoff ($\le4.1\times10^{-15}$, Fig.~\ref{fig:exp5}(a)). Euler--Maruyama converges with observed strong order $0.51$. Table~\ref{tab:pos} confirms Proposition~\ref{prop:pos} with coarse steps and large volatility. Euler--Maruyama produces non-positive values on up to $53\%$ of the paths, while the splittings never do. The observed rates agree with the one-step formula. For $\sigma=1.5$, $N=4$ the per-step probability is $\Phi(-1.2)=0.115$, so roughly $1-(1-0.115)^4\approx0.39$ of the paths are affected, against $38.1\%$ observed. For $\sigma=1$, $N=4$ the estimate is $0.136$, against $13.9\%$ observed.

\begin{table}[t]\centering\scriptsize
\caption{Experiment 5: fraction of GBM paths ($\mu=-0.4$, $T=1$, 20{,}000 paths) that become non-positive.}\label{tab:pos}
\begin{tabular}{cccc}\toprule
$\sigma$ & $N$ & Euler--Maruyama & Lie/Strang\\\midrule
1.0 & 4 & 13.92\% & 0.00\%\\
1.5 & 4 & 38.13\% & 0.00\%\\
1.5 & 8 & 25.64\% & 0.00\%\\
2.0 & 8 & 52.79\% & 0.00\%\\
\bottomrule\end{tabular}

\end{table}

\begin{figure}[t]\centering
\includegraphics[width=0.5\linewidth]{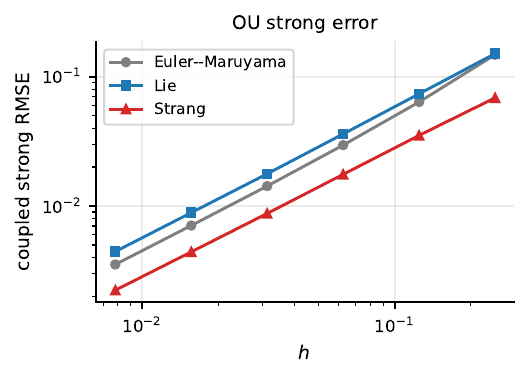}
\caption{Experiment 5: coupled OU strong RMSE. All methods have strong order one; the Strang noise placement halves the error constant (Proposition~\ref{prop:noise}).}\label{fig:ou-strong}
\end{figure}

\emph{OU} ($\lambda=3$, $m=1$, $\sigma=0.8$, $Z_0=0$, $T=2$): Table~\ref{tab:exp5} lists the second-moment bias computed from the exact recursions of Theorem~\ref{thm:ou}. The observed weak orders are $1.02$ (EM), $1.03$ (Lie) and $2.00$ (Strang); at $N=256$ the biases are $1.6\times10^{-3}$, $2.5\times10^{-3}$ and $9.8\times10^{-6}$. Figure~\ref{fig:exp5}(c) displays \eqref{eq:ou-stat}. The Strang stationary variance is accurate to within $2\%$ up to $\lambda h\approx0.35$, while EM diverges at $\lambda h=2$. The coupled strong errors (Fig.~\ref{fig:ou-strong}) all have order one ($1.02$, $1.01$, $0.99$). At every $N$, however, the Strang error is half the Lie error ($2.23\times10^{-3}$ versus $4.44\times10^{-3}$ at $N=256$, ratio $1.99$), exactly as predicted by Proposition~\ref{prop:noise}.

\begin{table}[t]\centering\scriptsize
\caption{Experiment 5: GBM strong RMSE at $T=1$ and absolute OU second-moment bias at $T=2$, with observed orders.}\label{tab:exp5}
\begin{tabular}{rccccc}\toprule
& \multicolumn{2}{c}{GBM strong RMSE} & \multicolumn{3}{c}{OU second-moment bias}\\\cmidrule(lr){2-3}\cmidrule(lr){4-6}
$N$ & Euler--Maruyama & Lie/Strang & Euler--Maruyama & Lie & Strang\\\midrule
8 & $1.11\times10^{-1}$ & $8.06\times10^{-16}$ & $6.892\times10^{-2}$ & $9.929\times10^{-2}$ & $9.380\times10^{-3}$\\
16 & $7.73\times10^{-2}$ & $5.22\times10^{-16}$ & $2.848\times10^{-2}$ & $4.495\times10^{-2}$ & $2.460\times10^{-3}$\\
32 & $5.35\times10^{-2}$ & $1.66\times10^{-15}$ & $1.339\times10^{-2}$ & $2.125\times10^{-2}$ & $6.224\times10^{-4}$\\
64 & $3.80\times10^{-2}$ & $7.32\times10^{-16}$ & $6.529\times10^{-3}$ & $1.031\times10^{-2}$ & $1.561\times10^{-4}$\\
128 & $2.65\times10^{-2}$ & $4.01\times10^{-15}$ & $3.229\times10^{-3}$ & $5.078\times10^{-3}$ & $3.905\times10^{-5}$\\
256 & $1.87\times10^{-2}$ & $3.07\times10^{-15}$ & $1.606\times10^{-3}$ & $2.520\times10^{-3}$ & $9.765\times10^{-6}$\\
\midrule order & 0.51 & -- & 1.02 & 1.03 & 2.00\\
\bottomrule\end{tabular}

\end{table}

\subsection{Experiment 6: learned Neural SDE}\label{sec:exp6}
\begin{figure}[t]\centering
\includegraphics[width=\linewidth]{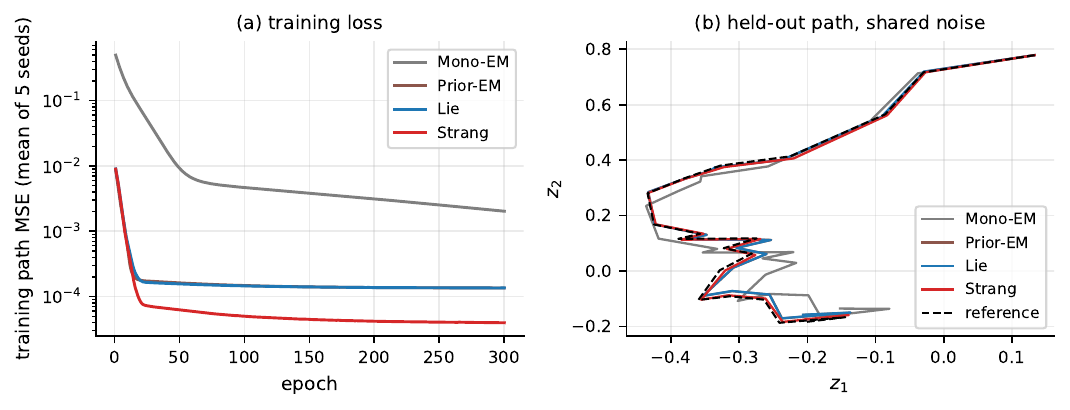}
\caption{Experiment 6. (a) Mean training path MSE. (b) A held-out path under shared noise.}\label{fig:exp6}
\end{figure}

We learn the drift of $dZ=f(Z)dt+0.25\,dB$ with $f$ from \eqref{eq:spiral}, $T=1$, $N=20$, with the diffusion known. The models are Mono-EM (network learns the full drift), Prior-EM ($Az+r_\theta$ with EM) and the stochastic Lie and Strang layers \eqref{eq:sde-layers}. All are trained for 300 epochs on paths with shared coarse Brownian increments, over five seeds. Besides pathwise errors on 64 test paths, we report weak errors of the terminal mean and covariance from 4000 fresh model paths and 4000 reference paths started at $z_0=(0.7,-0.35)$, together with the Monte Carlo floor obtained from two independent reference ensembles (Table~\ref{tab:exp6}, Fig.~\ref{fig:exp6}).

\begin{table}[t]\centering\scriptsize
\caption{Experiment 6: learned Neural SDE (mean $\pm$ std, 5 seeds). Weak errors are Euclidean/Frobenius norms of the differences of terminal mean vectors and covariance matrices.}\label{tab:exp6}
\begin{tabular}{lcccc}\toprule
Model & Path RMSE & Terminal RMSE & Weak mean err. & Weak cov.\ err.\\\midrule
Mono-EM & 0.0461 $\pm$ 0.0127 & 0.0374 $\pm$ 0.0061 & 0.0463 $\pm$ 0.0093 & 0.0012 $\pm$ 0.0004\\
Prior-EM & 0.0117 $\pm$ 0.0006 & 0.0130 $\pm$ 0.0010 & 0.0025 $\pm$ 0.0011 & 0.0016 $\pm$ 0.0003\\
Lie & 0.0117 $\pm$ 0.0006 & 0.0130 $\pm$ 0.0010 & 0.0025 $\pm$ 0.0011 & 0.0016 $\pm$ 0.0003\\
Strang & 0.0061 $\pm$ 0.0003 & 0.0070 $\pm$ 0.0007 & 0.0039 $\pm$ 0.0017 & 0.0009 $\pm$ 0.0002\\
\midrule Monte Carlo floor & -- & -- & 0.0030 & 0.0011\\
\bottomrule\end{tabular}

\end{table}

The pathwise results reproduce Proposition~\ref{prop:noise} in a learned model. Prior-EM and Lie have practically identical path errors ($0.0117$), because both inject the noise at the end of the step, whereas Strang reaches $0.0061$, a ratio of $1.92$ against the predicted value $2$. Prior knowledge again explains the gap to Mono-EM ($0.0461$). All prior-based models reach weak errors at the Monte Carlo floor, so the weak metrics cannot separate them at this sample size. Mono-EM's terminal mean error ($0.046$) is fifteen times above the floor. Compared with our preliminary study \cite{geiser2026sde}, the Strang advantage over Lie is confirmed over five seeds with a matched-prior baseline. It is attributed to its provable source, the noise placement, rather than to an unspecified benefit of symmetry.

\subsection{Experiment 7: computational cost}\label{sec:exp7}
Training times measured during Experiments 3--6 were affected by concurrent jobs and are not reported. Instead, we benchmarked all architectures in isolation: one forward and backward pass over a mini-batch of 48 trajectories with $N=20$, averaged over 300 repetitions on one CPU core (Table~\ref{tab:exp7}).

\begin{table}[t]\centering\scriptsize
\caption{Experiment 7: cost per mini-batch (48 trajectories, $N=20$). NFE: network evaluations per step; rel.: forward+backward time relative to Mono-Euler; graph: floats stored for the backward pass.}\label{tab:exp7}
\begin{tabular}{lcccccc}\toprule
Model & \#par. & NFE/step & F+B [ms] & rel. & Inference [ms] & Graph [$10^3$ floats]\\\midrule
Mono-Euler & 162 & 1 & 1.55 & 1.00 & 0.51 & 107.8\\
Mono-Heun & 162 & 2 & 2.67 & 1.72 & 1.12 & 209.6\\
Prior-Euler & 162 & 1 & 1.75 & 1.13 & 0.76 & 111.8\\
Prior-Heun & 162 & 2 & 3.09 & 1.99 & 1.52 & 217.5\\
Lie & 162 & 2 & 3.05 & 1.97 & 1.28 & 211.6\\
Strang & 162 & 2 & 2.96 & 1.91 & 1.29 & 213.6\\
Strang-learned $A$ & 166 & 2 & 3.04 & 1.96 & 1.39 & 213.7\\
\bottomrule\end{tabular}

\end{table}

Cost is governed by the number of network evaluations. Euler-type models need one evaluation per step and all Heun-type models two. A Strang training step costs $1.91$ times a Mono-Euler step and is slightly cheaper than Prior-Heun ($1.99$): the known linear part enters through two small matrix products instead of being re-evaluated inside each Heun stage. Learning $A$ adds about $3\%$, because the $2\times2$ exponential and its derivative are computed once per batch. The stored graph, which determines memory for backpropagation, is about twice that of Euler for every Heun-type model. Theorem~\ref{thm:rev} would allow it to be reduced to $O(1)$ in $N$ at the price of the fixed-point iterations. At equal cost, therefore, the Strang layer should be compared with Prior-Heun, and against that baseline its advantages are the stiffness robustness and resolution independence demonstrated above. The training times of our preliminary study \cite{geiser2026sde} (Strang $3.5\times$ monolithic) included a more expensive composition with two residual half-steps; the layout of \eqref{eq:strang} avoids this overhead for deterministic models.

%=====================================================================
\section{Discussion, Limitations and Conclusion}\label{sec:discussion}
%=====================================================================
\paragraph{What splitting does and does not provide.}
The experiments separate three effects that were conflated in earlier comparisons. (i) \emph{Prior knowledge} of a linear part produces the largest accuracy gain on the training grid (one to two orders of magnitude in Experiments~3, 4 and 6), whether or not the scheme is split. (ii) \emph{Splitting with exact subflows} adds stiffness robustness (Experiment~2, Theorem~\ref{thm:stab}) and resolution independence of the learned residual (Experiment~3, Theorem~\ref{thm:modified}). It also brings provably bounded gradients and invertibility (Theorems~\ref{thm:grad}, \ref{thm:rev}). (iii) \emph{Symmetry} raises the order (Lemma~\ref{lem:even}, Theorem~\ref{thm:yoshida}). In the stochastic setting it places the noise at the midpoint and halves the pathwise error (Proposition~\ref{prop:noise}, Experiments 5 and 6). When the problem is non-stiff and only evaluated at the training resolution, a matched-prior unsplit Heun model is as accurate as a split model at equal cost (Experiments~3 and~4). We regard this negative result as important for an honest assessment of splitting architectures.

\paragraph{Limitations.}
The theory assumes smooth, globally Lipschitz residuals. The constants in Theorems~\ref{thm:local}--\ref{thm:uat} are not sharp and can be pessimistic for trained networks. The weak-order results of Sect.~\ref{sec:sde} are proved only for linear model problems; for multiplicative noise in several dimensions, iterated stochastic integrals and L\'evy areas matter \cite{kloeden1992}. The experiments use two-dimensional systems, small networks and synthetic data. They do not include high-dimensional latent models, real irregular time-series benchmarks such as those of \cite{oh2024,kidger2020}, adaptive step sizes or continuous adjoints. Learning $A$ without a prior was less accurate than knowing it. Better parametrisations, for example block-diagonal or low-rank linear parts in latent space, are a natural next step. Finally, our cost model counts network evaluations; for large $d$ the matrix exponential must be replaced by Krylov or structured approximations \cite{hochbruck2010}.

\paragraph{Future work.}
Promising directions are splitting-aware latent Neural ODE/SDE models for irregular clinical and sensor data with the diffusion families of \cite{oh2024}, and reversible memory-free training based on Theorem~\ref{thm:rev}. Another direction is learned multi-operator splittings in which the composition coefficients are themselves trained under order conditions, together with symplectic and conservative splittings for physical systems.

\paragraph{Conclusion.}
We developed operator splitting architectures for Neural ODEs and Neural SDEs and analysed them in a unified way. We proved accuracy, stability, gradient, invertibility, approximation and step-size transfer results, and exact results for stochastic model problems. Seven reproducible experiments confirm each prediction quantitatively. The central message is that splitting should be used where it has provable leverage: exact treatment of stiff or structured parts, resolution-independent learned residuals, and correct placement of noise. Its accuracy gains should always be measured against matched-prior baselines.

\begin{credits}
\subsubsection{\discintname}
The author has no competing interests to declare that are relevant to the content of this article.
\end{credits}

\end{document}